\documentclass[11pt]{article}
\usepackage{microtype}
\usepackage[textwidth=6.2in,textheight=8.5in,centering]{geometry}
\usepackage{graphicx} 
\usepackage{epsfig}
\usepackage{caption}
\usepackage{amsfonts}
\usepackage{amssymb}
\usepackage{amsmath}
\usepackage{amsthm}
\usepackage{needspace}
\usepackage[normalem]{ulem}
\usepackage{enumitem}
\usepackage{graphics}
\usepackage[hidelinks]{hyperref}
\usepackage{float}
\usepackage{pict2e}
\usepackage{cite}
\usepackage{subfigure}
\usepackage[subnum]{cases}
\usepackage{multirow}
\usepackage{comment}
\usepackage{xcolor}
\usepackage{cleveref}
\usepackage{authblk}
\usepackage{tikz}
\usepackage{array} 
\usepackage{booktabs} 

\usepackage{color}

\newtheorem{theorem}{Theorem}
\newtheorem{lemma}{Lemma}
\newtheorem{observation}{Observation}
\newtheorem{corollary}{Corollary}
\newtheorem{proposition}{Proposition}
\newcommand{\Z}{\mathbb Z}
\newcommand{\SP}{\mathrm{SP}_5^+}
\newcommand{\C}{\mathcal C}
\newcommand{\Np}{N^+}
\newcommand{\Nm}{N^-}
\newcommand{\negcl}[1]{(K_{#1},-)}
\newcommand{\MRS}{M\'a\v{c}ajov\'a, Raspaud and \v{S}koviera}
\newcommand{\arxivref}[1]{\href{https://arxiv.org/abs/#1}{arXiv:#1}}
\definecolor{posred}{RGB}{204,32,38}
\definecolor{negblue}{RGB}{26,75,187}
\tikzset{
 vertex/.style={circle,draw=black,fill=white,inner sep=0pt,minimum size=4.9pt,line width=.68pt},
 positiveEdge/.style={draw=posred,solid,line width=.93pt,line cap=round},
 negativeEdge/.style={draw=negblue,dash pattern=on 3.25pt off 1.9pt,line width=.87pt,line cap=round},
 lab/.style={font=\normalsize,inner sep=0pt}
}
\hypersetup{pdftitle={Brooks' theorem for circular colorings of signed graphs},
            pdfauthor={Huan Zhou}}

\title{Brooks' theorem for circular colorings of signed graphs}
\author{Huan Zhou}
\affil{\small School of Science, Jimei University, Xiamen, China.\quad \href{mailto:huanzhou@jmu.edu.cn}{\texttt{huanzhou@jmu.edu.cn}}}
\date{}

\begin{document}
\maketitle
\vspace{-2.4em}

\begin{abstract}
A circular $r$-coloring of a signed graph assigns to each vertex a
point on a circle of circumference $r$. The circular distance between
the colors of adjacent vertices must be at least $1$ on negative edges
and at most $r/2-1$ on positive edges. We prove that every connected signed graph of odd maximum degree $\Delta\ge5$ is circular $\Delta$-colorable unless it is isomorphic,
up to switching, to the all-negative $K_{\Delta+1}$ or to the signed
$K_6$ whose negative edges form a $5$-cycle. Each exception has
circular chromatic number $\Delta+1$.  Together with the results of \MRS\ for even $\Delta$ and of Li and Wang for $\Delta=3$, this gives a Brooks-type theorem for all
maximum degrees.
\end{abstract}

\noindent\textbf{Mathematics Subject Classification (2020).}
05C15, 05C22.

\medskip
\noindent\textbf{Keywords.}
Signed graph, circular chromatic number, Brooks' theorem.

\section{Introduction}\label{sec:intro}

A graph of maximum degree $\Delta$ can be properly colored with
$\Delta+1$ colors by a greedy algorithm. Brooks~\cite{Brooks} proved
that if the graph is connected, then $\Delta$ colors suffice unless
it is a complete graph or an odd cycle. In this paper, we consider
Brooks' theorem for circular colorings of signed graphs.

A \emph{signed graph} $(G,\sigma)$ consists of a graph $G$ and a
mapping $\sigma:E(G)\to\{+1,-1\}$, called a \emph{signature} of $G$.
An edge $e$ is positive if $\sigma(e)=+1$ and negative otherwise.
We write $(G,-)$ when all edges are negative. The sign of a cycle
is the product of the signs of its edges. All graphs are finite
and simple unless otherwise stated.

\emph{Switching} a vertex $v$ reverses the signs of all edges incident
with $v$. Switching a set $X$ of vertices reverses precisely the signs
of the edges with exactly one end in $X$~\cite{SignedGraphs}.
Two signatures are \emph{switching
equivalent} if one can be obtained from the other by switching.
Two signed graphs are \emph{isomorphic} if, after switching one of
them, there is an isomorphism of their underlying graphs that
preserves edge signs. 

We use the sign convention of Naserasr and Zhou~\cite{NZ}. Thus the roles of positive and negative edges in the definitions of coloring in~\cite{MRS,NWZ,LW,Zaslavsky} are interchanged.

Zaslavsky~\cite{Zaslavsky} introduced the notion of coloring signed
graphs. Following \MRS~\cite{MRS}, let
\[
 M_{2k}=\{\pm1,\pm2,\ldots,\pm k\}
 \quad\text{and}\quad M_{2k+1}=M_{2k}\cup\{0\}.
\]
A \emph{proper $d$-coloring} of $(G,\sigma)$ is a mapping
$f:V(G)\to M_d$ such that $f(u)\ne-\sigma(uv)f(v)$ for every edge $uv$.
\MRS~\cite{MRS} proved that every connected signed graph of maximum
degree $\Delta\ge2$ has a proper $\Delta$-coloring unless it is
isomorphic to $\negcl{\Delta+1}$ or is a negative cycle.
Schweser and Stiebitz~\cite{SS} extended this result to list colorings.

Switching a vertex of color $i$ amounts to replacing $i$ by $-i$.
When $d$ is even, the colors in $M_d$ come in pairs. When $d$ is odd,
the color $0$ is fixed by switching. In particular, the vertices
colored $0$ form an independent set, whereas two vertices of the
same nonzero color may be joined by a positive edge.

In the circular coloring of signed graphs introduced by Naserasr,
Wang and Zhu~\cite{NWZ}, all colors play the same role. For integers
$p\ge 2q>0$ with $p$ even, let $\Z_p=\{0,1,\ldots,p-1\}$ and let
$d_p(i,j)=\min\{|i-j|,p-|i-j|\}$. A \emph{circular $(p,q)$-coloring}
of $(G,\sigma)$ is a mapping $f:V(G)\to\Z_p$ such that
\[
 \begin{aligned}
 d_p(f(u),f(v))&\ge q &&\text{if }uv\text{ is negative},\\
 d_p(f(u),f(v))&\le p/2-q &&\text{if }uv\text{ is positive}.
 \end{aligned}
\]
The \emph{circular chromatic number} $\chi_c(G,\sigma)$ is the
infimum of such ratios $p/q$, or $1$ if $G$ is edgeless.
We call $(G,\sigma)$ \emph{circular $r$-colorable} if $\chi_c(G,\sigma)\le r$.
For an integer $d\ge2$, a signed graph is circular $d$-colorable
if and only if it admits a circular $(2d,2)$-coloring~\cite{NWZ}.
Translating all colors preserves a coloring. Switching at $v$ replaces
$f(v)$ by its antipode $f(v)+p/2$ in $\Z_p$.

\begin{figure}[!htbp]
\centering
\begin{tikzpicture}[x=1cm,y=1cm]
\begin{scope}
 \coordinate (a) at (0,-.18); \coordinate (b) at (0,1.1);
 \coordinate (c) at (-1.23,-.95); \coordinate (d) at (1.23,-.95);
 \coordinate (s) at (0,-.95);
 \draw[negativeEdge] (s)--(c)--(b)--(d)--(a)--(c) (a)--(b);
 \draw[positiveEdge] (s)--(d);
 \foreach \i in {a,b,c,d,s} \node[vertex] at (\i) {};
 \node[lab] at (0,-1.56) {(a) $K_4^\circ$};
\end{scope}
\begin{scope}[xshift=3.84cm]
 \foreach \i/\x in {1/-.94,2/.94}{
  \coordinate (t\i) at (\x,1.03);
  \coordinate (b\i) at (\x,-1.03);
  \coordinate (l\i) at ({\x-.49},0);
  \coordinate (r\i) at ({\x+.49},0);
  \draw[negativeEdge] (t\i)--(l\i)--(b\i)--(r\i)--cycle (l\i)--(r\i);
 }
 \draw[positiveEdge] (t1)--(t2);
 \draw[negativeEdge] (b1)--(b2);
 \foreach \i in {t1,b1,l1,r1,t2,b2,l2,r2} \node[vertex] at (\i) {};
 \node[lab] at (0,-1.56) {(b) $\widehat D$};
\end{scope}
\begin{scope}[xshift=7.68cm]
 \foreach \i in {1,...,8} \coordinate (w\i) at ({90+45*\i}:1.19);
 \draw[negativeEdge] (w1)--(w2)--(w3)--(w4)--(w5)--(w6)--(w7)--(w8)--cycle
            (w1)--(w3) (w5)--(w7) (w2)--(w6);
 \draw[positiveEdge] (w4)--(w8);
 \foreach \i in {1,...,8} \node[vertex] at (w\i) {};
 \node[lab] at (0,-1.56) {(c) $\widehat W$};
\end{scope}
\begin{scope}[xshift=11.52cm]
 \coordinate (a) at (0,1.14); \coordinate (b) at (-1.31,-1.0);
 \coordinate (c) at (1.31,-1.0); \coordinate (d) at (0,.35);
 \coordinate (e) at (-.58,-.62); \coordinate (f) at (.58,-.62);
 \draw[negativeEdge] (a)--(b)--(c)--cycle (b)--(e)--(d)--(f)--(c);
 \draw[positiveEdge] (a)--(d) (e)--(f);
 \foreach \i in {a,b,c,d,e,f} \node[vertex] at (\i) {};
 \node[lab] at (0,-1.56) {(d) $\widehat T$};
\end{scope}
\begin{scope}[xshift=1.92cm,yshift=-3.55cm]
 \foreach \i in {1,...,4}{
    \coordinate (u\i) at ({225-90*\i}:1.50);
    \coordinate (v\i) at ({225-90*\i}:.76);
 }
 \draw[negativeEdge] (u3)--(u2)--(u1)--(u4) (v2)--(v1)--(v4)--(v3)
            (u2)--(v2) (u3)--(v3) (u4)--(v4);
 \draw[positiveEdge] (u3)--(u4) (u1)--(v1) (v2)--(v3);
 \foreach \i in {1,...,4}{
   \node[vertex] at (u\i) {}; \node[vertex] at (v\i) {};
 }
 \node[lab] at (0,-1.56) {(e) $\widehat Q$};
\end{scope}
\begin{scope}[xshift=5.76cm,yshift=-3.55cm]
 \foreach \i in {0,...,4}{
   \coordinate (v\i) at ({90-72*\i}:1.28);
   \coordinate (u\i) at ({90-72*\i}:.63);
   \draw[negativeEdge] (v\i)--(u\i);
 }
 \draw[negativeEdge] (v0)--(v1)--(v2)--(v3)--(v4)--cycle;
 \draw[positiveEdge] (u0)--(u2)--(u4)--(u1)--(u3)--cycle;
 \foreach \i in {0,...,4}{
   \node[vertex] at (v\i) {}; \node[vertex] at (u\i) {};
 }
 \node[lab] at (0,-1.56) {(f) $\widehat P$};
\end{scope}
\begin{scope}[xshift=9.60cm,yshift=-3.55cm]
 \coordinate (z) at (0,0);
 \foreach \i in {0,...,4}{
   \coordinate (v\i) at ({90-72*\i}:1.28);
   \draw[positiveEdge] (z)--(v\i);
 }
 \draw[positiveEdge] (v0)--(v2)--(v4)--(v1)--(v3)--cycle;
 \draw[negativeEdge] (v0)--(v1)--(v2)--(v3)--(v4)--cycle;
 \foreach \i in {z,v0,v1,v2,v3,v4} \node[vertex] at (\i) {};
 \node[lab] at (0,-1.56) {(g) $\SP$};
\end{scope}
\end{tikzpicture}
\caption{The six additional forbidden subgraphs for $d=3$
from Li and Wang~\cite{LW}, with signs reversed, and the additional
forbidden subgraph for $d=5$. Positive edges are solid red and
negative edges are dashed blue.}
\label{fig:exceptions}
\end{figure}
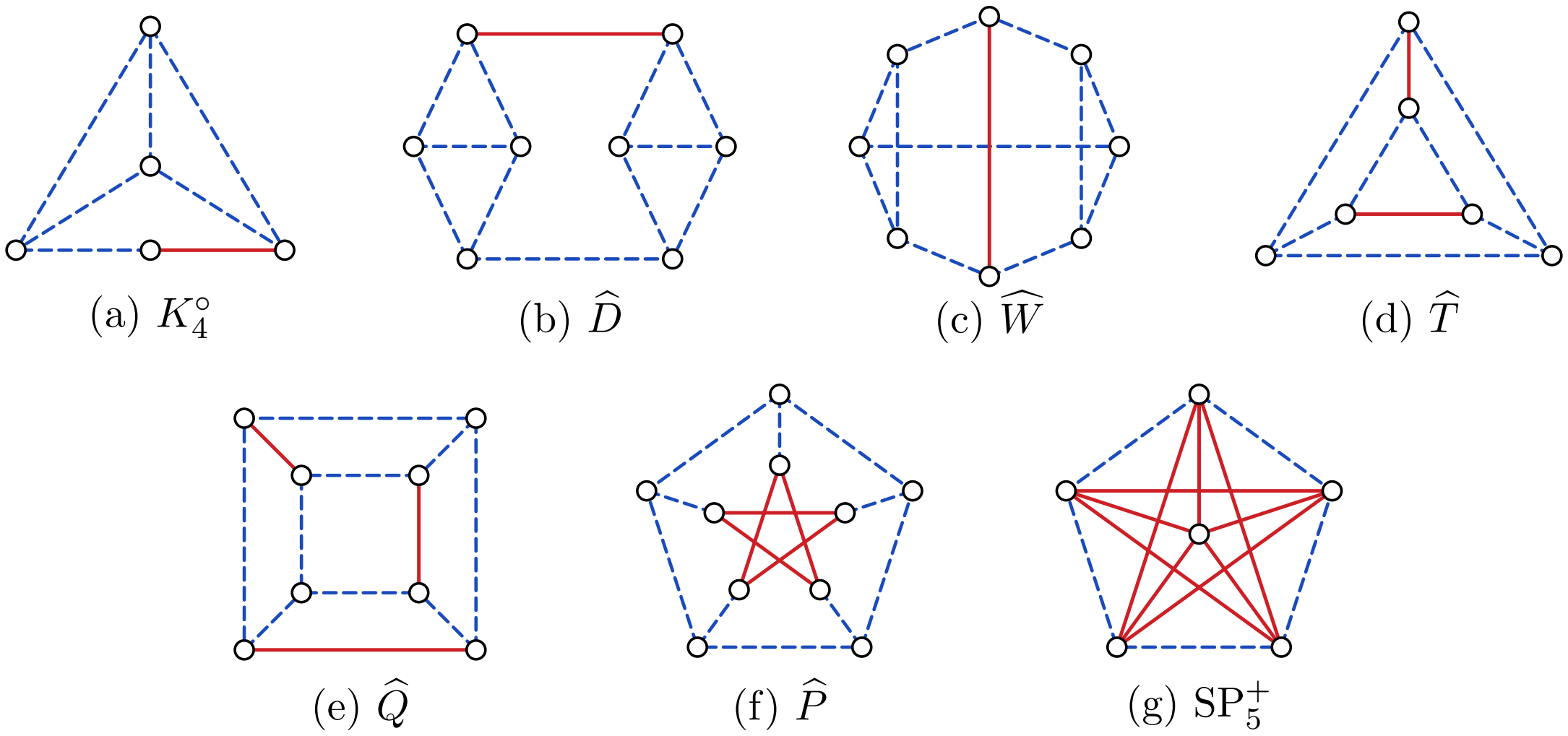

It is natural to ask whether Brooks' theorem holds for circular
colorings of signed graphs. Naserasr and Zhou~\cite{NZ} observed that
the theorem of \MRS\ settles this for even maximum degree. They asked for the best upper bound on
$\chi_c(G,\sigma)$ when $G$ is connected, $\Delta(G)=d$ is odd
and $(G,\sigma)$ is not isomorphic to $\negcl{d+1}$. For $d=3$ they
proved the sharp bound $10/3$, attained by the signed triangular prism
$\widehat T$, the signed Petersen graph $\widehat P$ and $K_4^\circ$
in Figure~\ref{fig:exceptions}.

Recently, Li and Wang~\cite{LW} characterized the
circular $3$-colorable signed subcubic graphs. Their
forbidden subgraphs are $\negcl{4}$ and the first six signed graphs
in Figure~\ref{fig:exceptions}.

For odd $d\ge7$, we prove that a signed graph of maximum degree at
most $d$ is circular $d$-colorable if and only if it contains no
subgraph isomorphic to $\negcl{d+1}$. For $d=5$, the only forbidden
subgraph besides $\negcl{6}$ is the \emph{signed Paley plus graph}
$\SP$~\cite{Paley}, the signed $K_6$ whose negative edges form a
$5$-cycle. Together with the preceding results, this gives the
following version of Brooks' theorem.

\begin{theorem}\label{thm:main}
For each integer $d\ge1$, a signed graph $(G,\sigma)$ with
$\Delta(G)\le d$ is circular $d$-colorable if and only if it
contains no subgraph isomorphic to any of the following.
\begin{enumerate}[label=\textup{(\roman*)},itemsep=1pt,topsep=3pt]
\item The all-negative complete graph $\negcl{d+1}$.
\item For $d=2$, a negative cycle of length at least four.
\item For $d=3$, any of the six graphs in Figure~\ref{fig:exceptions}\textup{(a)--(f)}.
\item For $d=5$, the graph $\SP$ in Figure~\ref{fig:exceptions}\textup{(g)}.
\end{enumerate}
\end{theorem}

Every forbidden graph except $K_4^\circ$ is $d$-regular and hence
can occur only as a component. In $K_4^\circ$ the subdivision
vertex has degree two.

For $d=1$, every edge is isomorphic to $\negcl{2}$. For $d=2$,
switch so that all edges are positive except one in each negative
cycle. If all edges are positive, a constant $(4,2)$-coloring suffices.
On a negative $\ell$-cycle, the triangle inequality along the positive
path gives $q\le(\ell-1)(p/2-q)$, hence
$\chi_c(G,\sigma)\ge 2\ell/(\ell-1)>2$. A negative triangle is
isomorphic to $\negcl{3}$.

Li and Wang~\cite{LW} proved the result for $d=3$. For $d\ge4$
we give a self-contained proof by constructing circular
$(2d,2)$-colorings.

A signed graph $(G,\sigma)$ is \emph{circular $r$-critical} if
$\chi_c(G,\sigma)>r$ and every proper subgraph is circular $r$-colorable. The following corollary answers a question of Li and Wang~\cite[Problem~4.1]{LW}.

\begin{corollary}\label{cor:critical}
Let $d\ge4$ be an integer and $d\le r<d+1$. Up to isomorphism,
the only circular $r$-critical signed graph of maximum
degree at most $d$ is $\negcl{d+1}$, with the additional graph
$\SP$ when $d=5$.
\end{corollary}
\begin{proof}
Both exceptions have circular chromatic number $d+1$, as shown in
Section~\ref{sec:paley}. Each proper subgraph of either is circular
$d$-colorable by Theorem~\ref{thm:main}. Conversely, every circular
$r$-critical graph of maximum degree at most $d$ contains one of the
exceptions and hence equals it. The two graphs for $d=5$ are
nonisomorphic since $\SP$ has a positive triangle and
switching preserves the sign of every cycle.
\end{proof}

\section{The graph \texorpdfstring{$\SP$}{SP5+} and the even case}\label{sec:paley}

In a circular $(p,q)$-coloring of $\negcl{d+1}$, consecutive colors
in cyclic order are separated by at least $q$, so $p\ge(d+1)q$.
The colors $0,2,\ldots,2d$ in $\Z_{2d+2}$ give equality.
Hence $\chi_c(K_{d+1},-)=d+1$.

\begin{proposition}\label{prop:paley}
$\chi_c(\SP)=6$.
\end{proposition}
\begin{proof}
Let $v_0v_1v_2v_3v_4v_0$ be the cycle of negative edges and let $z$
be the sixth vertex. Giving $z$ color $0$ and $v_0,\ldots,v_4$
colors $0,2,0,2,4$, respectively, gives a circular $(12,2)$-coloring.

Suppose that $\SP$ admits a circular $(p,q)$-coloring with $p<6q$.
By translation we may assume that $z$ has color $0$. Since each
$zv_i$ is positive, the color of $v_i$ has an integer representative
$x_i$ in $[q-p/2,p/2-q]$. For indices modulo five,
\[
 |x_{i+1}-x_i|\ge q
 \qquad\text{and}\qquad
 |x_{i+2}-x_i|\le p/2-q<2q.
\]
Indeed, $v_iv_{i+2}$ is positive and the other possibility
$|x_{i+2}-x_i|\ge p/2+q$ is excluded by $p-2q<p/2+q$.
Thus $x_{i+1}-x_i$ and $x_{i+2}-x_{i+1}$ have opposite signs for
each $i$, which is impossible around a $5$-cycle.
\end{proof}

For completeness we give the greedy argument for even $d$. We
will also use its ordinary graph version in Section~\ref{sec:odd}.
The choice of the first two vertices follows Lov\'asz~\cite{Lovasz}.

\begin{proof}[Proof of Theorem~\ref{thm:main} for even $d\ge4$]
It suffices to consider a connected signed graph $(H,\pi)$ of maximum
degree at most $d$ which is not isomorphic to $\negcl{d+1}$.
We use only the $d$ colors $0,2,\ldots,2d-2$ in $\Z_{2d}$. Their
pairwise distances are even and, since $d$ is even, the antipode
of each color is also in the set. Hence a neighbor of color $i$
forbids exactly one color, namely $i$ on a negative edge and
$i+d$ modulo $2d$ on a positive edge.
If $d_H(v)<d$, we color the
vertices in nonincreasing order of their distance from $v$. Each vertex
other than $v$ has an uncolored neighbor closer to $v$, so at most $d-1$
colors are forbidden at each step. If $v$ is a cut vertex, we apply
this argument to each component of $H-v$ together with $v$ and rotate
the colorings to agree at $v$.

We may assume that $H$ is $d$-regular and $2$-connected. If two neighbors
$x,y$ of $v$ can be colored to forbid the same color at $v$ and $H-\{x,y\}$ is
connected, we color $x,y$ first and then color the remaining vertices
in nonincreasing order of their distance from $v$ in $H-\{x,y\}$.
At most $d-1$ colors are forbidden at $v$.

If $H=K_{d+1}$, fix $v$ and switch its positive neighbors
to make all edges at $v$ negative. By hypothesis some edge $xy$ is
positive. Give $x,y$ the same color. After completing the coloring,
add $d$ modulo $2d$ at the switched vertices to recover a coloring
of the original signed graph.

Otherwise it suffices to find nonadjacent $x,y$ as above, since we
can prescribe the color each forbids at $v$. If $H$ is $3$-connected,
take the first three vertices $x,v,y$ of a shortest path between
two nonadjacent vertices. Otherwise let $\{v,z\}$ be a vertex cut
and put $F=H-v$. Each component of $F-z$ contains a neighbor of $v$
since $H-z$ is connected. In each of two such components choose a
neighbor of $v$ farthest from $z$ in $F$, say $x$ and $y$.

If a component of $F-x$ misses $z$, it contains a neighbor of $v$
since $H-x$ is connected. Every path in $F$ from this neighbor to $z$
passes through $x$, contrary to the choice of $x$. The same holds for
$y$. Since $x,y$ lie in different components of $F-z$, deleting both
leaves all remaining vertices of $F$ connected to $z$. As $v$ has a
third neighbor, $H-\{x,y\}$ is connected.
\end{proof}

\section{The case of odd maximum degree}\label{sec:odd}

Let $d=2k+1$, where $k\ge2$. Let $(G,\sigma)$ be a connected signed
graph with $\Delta(G)\le d$. Assume that $(G,\sigma)$ is not
isomorphic to $\negcl{d+1}$ and, if $d=5$, is not isomorphic
to $\SP$. For a signature $\tau$ switching equivalent to $\sigma$,
let $M$ be the spanning subgraph of $G$ consisting of the negative
edges of $(G,\tau)$. Let $\Np(v)$ and $\Nm(v)$ be the sets of positive
and negative neighbors of $v$, respectively. The corresponding degrees
are $d^\pm(v)=|N^\pm(v)|$. We use a subscript to specify the
signature when needed.

\begin{lemma}\label{lem:degree}
There exists a signature $\tau$ switching equivalent to $\sigma$
such that $d^-(v)\le k$ for every $v\in V(G)$.
\end{lemma}
\begin{proof}
Whenever $d^-(v)>k$, switch $v$. Since $d_G(v)\le 2k+1$, we have
$d^+(v)<d^-(v)$ before the switch. Thus each switch reduces the
number of negative edges, so the process terminates.
\end{proof}

In a circular $(2d,2)$-coloring, the distance between the colors of
two adjacent vertices must be at least $2$ on a negative edge and
at most $d-2=2k-1$ on a positive edge. Consider the $k$ colors
\[
                         1,3,\ldots,2k-1.
\]
Any two distinct colors in this set are at distance at least $2$
and at most $2k-2$. Thus a proper $k$-coloring of $M$ with these
colors is a circular $(2d,2)$-coloring of $(G,\tau)$.

\begin{lemma}\label{lem:components}
Suppose that $\Delta(M)\le k$. If $(G,\sigma)$ has no circular
$(2d,2)$-coloring, then $M$ has a component isomorphic to $K_{k+1}$
when $k\ge3$, or to an odd cycle
$C_{-\ell}=(C_\ell,-)$ when $k=2$.
\end{lemma}
\begin{proof}
If $k\ge3$, the ordinary Brooks theorem gives a proper $k$-coloring
of every component other than $K_{k+1}$. If $k=2$, isolated vertices, paths and even
cycles are $2$-colorable. The assertion follows from the preceding
observation and switching invariance.
\end{proof}

For each signature, let $\C$ consist of the $K_{k+1}$ components of
$M$ if $k\ge3$, and the odd cycle components of $M$ if $k=2$.
We identify each component of $M$ with its vertex set. Suppose that
$\Delta(M)\le k$. As in the proof of Lemma~\ref{lem:components}, color
all components of $M$ outside $\C$ with $1,3,\ldots,2k-1$.

We use the colors $0,1,\ldots,2k$ on the subgraph of $G$ induced by
$\bigcup_{C\in\C}C$. Among these colors the only pair forbidden
on a positive edge is $\{0,2k\}$. In particular, all edges to the
previously colored vertices are satisfied, since they are positive
and neither $0$ nor $2k$ was used outside $\C$.

Let $C_0$ and $C_{2k}$ be the sets of vertices to receive colors $0$
and $2k$, respectively. We want disjoint sets meeting each $C\in\C$
in one vertex each, with no positive edge between them.

For $k\ge3$, any two distinct vertices of $C$ can receive $0$ and
$2k$. Give the remaining vertices of $C$ the distinct colors
$2,4,\ldots,2k-2$. For $k=2$, choose the ends of a two-edge arc of
$C$ and color this arc $0,2,4$ in order. The other arc from $0$ to
$4$ has odd length. Color its internal vertices, if any, alternately
$3,1$, starting at the end of color $0$. For example, the colors on
a $7$-cycle in cyclic order are
\[
                         0,2,4,1,3,1,3.
\]
In fact, if $0$ and $4$ occur once each in a coloring of $C$ with
$0,1,2,3,4$, the even arc between them must have length two. On an
arc of length at least three, no internal vertex can receive $2$,
since it has an internal neighbor. Thus from $0$ to $4$ the internal
colors alternate between $3$ and $1$, starting with $3$ and ending
with $1$, so the arc has odd length.

It remains to determine which choices of $C_0$ and $C_{2k}$ are
ruled out by positive edges.

For each signature switching equivalent to $\sigma$, consider the
following numbers in the order given.
\begin{enumerate}[label=\textup{(\roman*)},topsep=3pt,itemsep=1pt]
\item The number of negative edges.
\item The number of members of $\C$.
\item When $k=2$, the number of path components of $M$ of odd length
whose ends have a common neighbor in $G$ outside the path.
\end{enumerate}
Length counts edges. These numbers are defined for every signature,
even if $\Delta(M)>k$. We call a signature
\emph{stable} if switching a vertex or the ends of a positive edge
cannot decrease this list lexicographically. Any signature minimizing
the list is stable. By the proof of Lemma~\ref{lem:degree},
$\Delta(M)\le k$ for every stable signature.

Fix a stable signature $\tau$ switching equivalent to $\sigma$.
We write $\tau'$, $M'$ and $\C'$ for the corresponding objects after
a switch.

\begin{observation}\label{obs:switch}
Let $xy$ be a positive edge with both ends in $\bigcup_{C\in\C}C$.
Switch $x,y$. Then $d_G(x)=d_G(y)=2k+1$, $|E(M')|=|E(M)|$ and
\begin{equation}\label{eq:delete}
              M-\{x,y\}=M'-\{x,y\}.
\end{equation}
If $\{x,y\}$ meets $h$ members of $\C$, then it meets at least $h$
members of $\C'$. If it meets exactly $h$ members of $\C'$, then
$|\C'|=|\C|$.
\end{observation}
\begin{proof}
Since $d^-(x)=d^-(y)=k$, the cut of $\{x,y\}$ contains $2k$
negative edges and at most $2k$ positive edges. By stability it
contains exactly $2k$ of each sign. Thus $d_G(x)=d_G(y)=2k+1$ and
$|E(M')|=|E(M)|$. Only edges in the cut change sign, giving~\eqref{eq:delete}.

Deleting $x,y$ from $M$ destroys $h$ members of $\C$ and creates
none. By~\eqref{eq:delete}, at most $|\C|-h$ members of $\C'$ avoid
both $x$ and $y$. Since stability gives $|\C'|\ge|\C|$, the result
follows. No bound on $\Delta(M')$ is needed.
\end{proof}

For $C\in\C$ and $v\in C$, the graph $C-v$ in $M$ is a $K_k$
if $k\ge3$ and a path of odd length if $k=2$. For any graph $P$
of the corresponding form, let $\partial P$ be all its vertices in
the first case and its two ends in the second. Thus $|\partial P|=k$.

\begin{lemma}\label{lem:structure}
Let $C,T$ be distinct members of $\C$.
The edges of $G$ between $C$ and $T$ are positive and form one of
the following graphs, apart from isolated vertices.
\begin{enumerate}[label=\textup{(\roman*)},topsep=3pt,itemsep=1pt]
\item A matching, possibly empty.
\item A star with center $x\in C$ and leaf set $T$, where
$T$ is a $K_{k+1}$, or the same with $C,T$ interchanged.
\item A double star with edge set
$\{xt:t\in T\}\cup\{cy:c\in C\}$ for some $x\in C$ and $y\in T$.
In this case both $C$ and $T$ are copies of $K_{k+1}$.
\end{enumerate}
Moreover, for each such edge $xy$ with $x\in C$ and $y\in T$,
either $\Np(x)=T$ or
\begin{equation}\label{eq:path}
         \Np(x)=\{y\}\cup\partial P
\end{equation}
for some component $P$ of $M$ of the above form outside $\C$.
The same assertion holds at $y$.
\end{lemma}

\begin{proof}
All edges between distinct components of $M$ are positive. For an
edge $xy$ as in the statement, switch its ends.
By Observation~\ref{obs:switch} with $h=2$, $x$ and $y$ belong to
distinct members of $\C'$ and $|\C'|=|\C|$.
Deleting $x$ from its new component leaves a component $P$ of
$M-\{x,y\}$ with
\[
             \partial P=\Nm_{\tau'}(x)=\Np_\tau(x)\setminus\{y\}.
\]
Since $\partial(C-x)=\Nm(x)$, we have $P\ne C-x$. If $P$ is
disjoint from $C$ and $T$, then it was already a component of $M$
and~\eqref{eq:path} holds. In this case $d^-(y)=k$, whereas
$d^-(z)=k-1$ for every $z\in\partial P$.

It remains to consider $P=T-y$. Then $\Np(x)=\Nm[y]$, the closed
neighborhood of $y$ in $M$. Each $z\in\Np(x)$ lies in $T$ and
satisfies $d^-(z)=k$. Applying the same argument to $xz$ for every
$z\in\Np(x)$ rules out~\eqref{eq:path} and gives $\Nm[z]=\Np(x)$.
Thus $\Np(x)$ is a complete component of $M$ and equals $T$.

If the edges between $C,T$ do not form a matching, say $x\in C$
has two neighbors in $T$, then $\Np(x)=T$. If there is another
edge $cy$ with $c\in C-x$ and $y\in T$, then $\Np(y)=C$ as well.
Two vertices complete to $T$ would force every vertex of $T$ to
be complete to $C$. The two cliques would then exhaust $G$ by
the degree bound and connectedness, and switching $C$ would give
$\negcl{2k+2}$, contrary to our assumption. The same holds with
$C,T$ interchanged. This proves the three alternatives.
\end{proof}

For $C\in\C$, a vertex $x\in C$ is called a \emph{center}
if $\Np(x)\in\C$. Since every member of $\C$ receives both
$0$ and $2k$, no center can belong to $C_0\cup C_{2k}$.
Let $L$ be the set of positive edges between distinct members of
$\C$ with neither end a center. By~\eqref{eq:path}, $L$ is a
matching in $G$, and no end of an edge in $L$ is incident with a
positive chord of its own cycle.

Suppose that $x\in C$ and $\Np(x)=T\in\C$. No other center $x'$
satisfies $\Np(x')=T$. Otherwise, for each $y\in T$, we would have
$\{x,x'\}\subseteq\Np(y)$ and $d^-(x)=d^-(x')=k$. This rules
out~\eqref{eq:path} at $y$ and forces $\Np(y)=C$ for every $y\in T$,
which we have just excluded. For each noncenter $y\in T$,
\eqref{eq:path} gives $d^-(z)=k-1$ for every
$z\in\Np(y)\setminus\{x\}$. Hence no edge in $L$ meets $T$.
Any center $y\in T$ satisfies $\Np(y)=C$ since $x\in\Np(y)$.
Thus $T$ contains at most one center.

To apply Hall's theorem we first describe the choices within each
member of $\C$.
For each $C\in\C$ take the noncenters of $C$ as vertices of a graph
$F_C$. If $k\ge3$, join every pair of vertices. If $k=2$, join
the ends of each two-edge arc of $C$ provided both ends are
noncenters. When $C$ contains at most one center, $F_C$ is connected.
Indeed, stepping by two around an odd cycle visits every vertex,
and we have deleted at most one vertex. The possible choices for
the two representatives in $C$ are the edges of $F_C$ whose ends
are not joined by a positive edge of $G$.

\begin{lemma}\label{lem:pairs}
If $C\in\C$ has at most one center, then
at least one edge of $F_C$ has ends not joined by a positive edge.
\end{lemma}
\begin{proof}
This is clear for a clique. Let $k=2$ and write
$C=v_0v_1\cdots v_{m-1}v_0$ with indices modulo $m$, where $m\ge5$.
Only positive chords of the form $v_iv_{i+2}$ can rule out a pair.

We first show that for $m\ge7$ these chords form a matching.
Suppose that $v_0v_2$ and $v_0v_{-2}$ are positive. Switch $v_0,v_2$.
In $M'$ the vertex $v_1$ is isolated and
$\Nm_\tau(v_{-2})\cup\{v_0\}\subseteq\Nm_{\tau'}(v_{-2})$.
Thus $d^-_{\tau'}(v_{-2})\ge3$, and $v_0$ and the entire path
$v_3\cdots v_{m-1}$ lie in the same component of $M'$.
By Observation~\ref{obs:switch} with $h=1$, $v_2$ lies in an odd
cycle component $D$ of $M'$ and $|\C'|=|\C|$.

Since $D$ meets $C$ only at $v_2$, $D-v_2$ is a whole component of
$M$ by~\eqref{eq:delete}. It is a path of odd length whose ends have
the common neighbor $v_2$. Every old component outside $C$ stays
unchanged or is absorbed whole into one of the two components
containing $v_0,v_2$. Neither is a path, and $v_1$ is isolated.
Thus the switch decreases the third number, contrary to stability.

Of the $m$ pairs at distance two, at most $(m-1)/2$ are excluded
by positive chords. A center excludes two more. Counting the two
orders for $0,4$, we obtain at least $m+1$ choices without a center
and at least $m-3$ with one center, for $m\ge7$.

Suppose now that $m=5$ and no pair can be chosen. If there is no
center, all five chords are positive. By Observation~\ref{obs:switch},
each $v_i$ has degree five and hence a unique neighbor $p_i$ outside $C$.
Switching $v_i,v_{i+2}$ gives the negative walk
\[
        p_i\,v_i\,v_{i-2}\,v_{i-1}\,v_{i+2}\,p_{i+2}.
\]
The two switched vertices lie in the same component of $M'$, so
by Observation~\ref{obs:switch} this component is an odd cycle.
Removing its four vertices in $C$ leaves
a path component of $M$ with ends $p_i,p_{i+2}$, possibly a single
vertex. Thus $p_0,p_2,p_4,p_1,p_3,p_0$ all lie in the same path
component of $M$. If the path had two distinct ends, this sequence
would alternate between them, which is impossible. Hence all $p_i$
coincide. These six vertices
have degree five and give the excluded graph $\SP$.

Finally, write the pentagon as $xabcdx$, where $x$ is a center and
$\Np(x)=T\in\C$. The chords $ac,ad,bd$ are positive. Applying
Observation~\ref{obs:switch} to $ac$ gives $d_G(a)=d_G(c)=5$.
Since $xc$ is absent,
$a$ has one neighbor $p$ outside $C$ and $c$ has two, say $u,v$.
Switch $a,c$. The vertex $b$ becomes isolated and $x$ becomes a leaf
of the component $U$ containing the negative path $xdap$.
By Observation~\ref{obs:switch}, $c$ lies in an odd cycle component
of $M'$ and $|\C'|=|\C|$. Removing $c$ from this cycle
leaves an old path component
of odd length with ends $u,v$ and common neighbor $c$. The old
component of $p$ is disjoint from this path and becomes $U$ by
attaching $xdap$ at $p$.

It remains to check that $U$ does not contribute to the third number.
If $U$ is an odd-length path $xdap\cdots z$, the old component
of $p$ was an even-length path, possibly a single vertex. All
neighbors of $x$ outside $U$ lie in $T$. As $C$ is a pentagon,
no vertex of $T$ is a center. By~\eqref{eq:path}, before the switch
each vertex of $T$ had outside $T$ just $x$ and the two ends of
an odd-length path component as neighbors. None is adjacent to $z$.
Thus $x,z$ have no common neighbor outside $U$. Again the third
number decreases, a contradiction.
\end{proof}

Consider the multigraph on $\C$ with one edge for each edge of $L$
between the corresponding members. A triangle with one center has
degree at most two in this multigraph. If the required sets $C_0,C_{2k}$
exist, the two noncenters of each such triangle receive $0$ and $4$.
Along a cycle of such triangles, the ends of each joining edge must
receive the same color, so the cycle must be even.

\begin{lemma}\label{lem:hall}
Suppose that
\begin{enumerate}[label=\textup{(\alph*)},topsep=3pt,itemsep=1pt]
\item\label{cond:one} each member of $\C$ has at most one center, and
\item\label{cond:cycle} the multigraph above has no odd cycle consisting
of triangles with one center each.
\end{enumerate}
Then there are disjoint subsets $C_0,C_{2k}$ of $\bigcup_{C\in\C}C$,
each meeting every $C\in\C$ in one vertex, such that the two vertices
in $C$ form an edge of $F_C$ and no positive edge joins $C_0$ to $C_{2k}$.
\end{lemma}

\begin{proof}
Form a bipartite graph with $L$ on the right. On the left take
only the members $C\in\C$ in which every noncenter is incident with
an edge of $L$. Join each such $C$ to the edges of $L$ meeting it.
Since $L$ is a matching in $G$, the degree of $C$ is the number of
its noncenters, at least two. Each vertex on the right has degree at
most two. Thus any $r$ vertices on the left have at least $r$ neighbors.
By Hall's theorem we can match each member on the left to a distinct
edge of $L$. Indeed, if a maximum matching misses a member, start
alternating paths there and let $S$ be the reachable left vertices.
Every neighbor of $S$ is reachable and must be matched, or we could
augment. Its partner belongs to $S$ and is not the starting member,
contrary to $|N(S)|\ge |S|$.

Color the unmatched edges of $L$ arbitrarily red or blue. Whenever
an unprocessed member $C$ on the left meets a colored edge, choose
one such edge. The edge matched to $C$ is still uncolored since
no other member is matched to it. Give it the other color and mark
$C$ as processed.

If $r>0$ members remain when we stop, they meet only the $r$
uncolored edges. There are at least $2r$ and at most $2r$ incidences
between them. Hence each remaining member has exactly two noncenters
and each uncolored edge joins two such members. These members must be
triangles with one center, forming cycles in the multigraph.
By~\ref{cond:cycle} the cycles are even. Color their edges alternately
red and blue, including the case of two parallel edges.

Give both ends of each edge in $L$ its color. If all noncenters of
$C$ are colored, both colors occur, so the connected graph $F_C$
contains a red-blue edge. If only some are colored, take an edge of
$F_C$ from a colored vertex to an uncolored one and give the latter
the opposite color. In either case the chosen pair cannot be positively
adjacent, since an end of an edge in $L$ has no positive chord.
If no noncenter is colored, use Lemma~\ref{lem:pairs} and color the
two vertices differently. Put the chosen red vertices in $C_0$ and
the chosen blue vertices in $C_{2k}$. Any positive edge between chosen
vertices in different members belongs to $L$ and has like-colored ends.
\end{proof}

We finish by choosing a signature for which the two conditions of
Lemma~\ref{lem:hall} hold.

\begin{lemma}\label{lem:switch}
There is a stable signature satisfying both conditions of
Lemma~\ref{lem:hall}.
\end{lemma}
\begin{proof}
Among the signatures switching equivalent to $\sigma$ that minimize
the list preceding Observation~\ref{obs:switch}, choose $\tau$ with the
fewest violations of~\ref{cond:one} and~\ref{cond:cycle}.
Count each member with at
least two centers once and each odd cycle in~\ref{cond:cycle} once.
Suppose a violation remains.

Let $C$ have at least two centers or be a triangle on such an odd
cycle. Take a center $x\in C$ and put $T=\Np(x)$. As shown after
Lemma~\ref{lem:structure}, $C$ cannot be the positive
neighborhood of any center. Hence $T$ has no center, since such a
center would have positive neighborhood $C$.

For any $y\in T$, write $\Np(y)=\{x\}\cup\partial P$ as in
\eqref{eq:path}. Switching $x,y$ replaces just $C,T,P$ by
\begin{equation}\label{eq:switch}
      R=C-x,\qquad B=(T-y)+x,\qquad A=P+y,
\end{equation}
where $y$ is joined to $\partial P$ in $A$. Thus
\[
      \Np_{\tau'}(y)=B,\qquad
      \Np_{\tau'}(x)=\{y\}\cup\partial R.
\]
By Observation~\ref{obs:switch} with $h=2$, the first two counts
are unchanged. For $k=2$ the paths $P$ and
$R$ each contribute one to the third count, via $y$ and $x$,
respectively. Hence the new signature still minimizes the list
and is stable.

Since $N_G(x)\subseteq C\cup T$ and $N_G(y)\subseteq T\cup\{x\}\cup P$,
neither $x$ nor $y$ has a neighbor in any surviving member of $\C$.
No center in such a member had positive neighborhood $C$ or $T$,
and no vertex there can now be complete to $A$ or $B$. Thus the
surviving members retain their centers and the edges of $L$ between them.
The chosen violation disappears. Any new violation involves $A$,
since $B$ is the positive neighborhood of $y$. There is at most one,
as a triangle with one center has degree at most two in the multigraph.
By minimality there is exactly one. Thus $A$ is involved in a
violation, and $B$ has no center since such a center would have
positive neighborhood $A$.

The switch produces a component $R$ of $M'$ outside $\C'$ and a
vertex $x\in B$ with $\Np_{\tau'}(x)=\partial R\cup\{y\}$. We use this
relation to keep the next switch from using $R$ again.

Let $b$ be a center in a member involved in a violation.
Let $W$ be a union of whole components of $M$, each of one of the
following two forms.
\begin{enumerate}[label=\textup{(\roman*)},topsep=3pt,itemsep=2pt]
\item A $K_k$ if $k\ge3$, or a path of odd length if $k=2$, denoted
by $J$, for which some vertex $a$ in a member of $\C$ with no center
satisfies
\begin{equation}\label{eq:W}
             \partial J\subseteq\Np(a)\subseteq W\cup\{b\}.
\end{equation}
\item For $k=2$, a triangle with one center and a noncenter $s$
adjacent to exactly one end of a single-edge component of $M$
contained in $W$.
\end{enumerate}
The empty set qualifies. Maximize $|W|$ over all choices of the
signature attaining the preceding minima, of $b$, and of $W$.

In (ii), $s$ meets no edge of $L$.
Otherwise its other two positive neighbors would be the ends of
the same path by~\eqref{eq:path}, necessarily both ends of the
given edge. Thus such a triangle has degree at most one in the
multigraph. In particular $W$ is disjoint from every member involved
in a violation.

If the member containing $b$ has another center, take that member
as $C$ and another center as $x$. Otherwise take for $C$ a neighboring
triangle on its odd cycle and let $x$ be its center. Then
$x\notin W\cup\{b\}$.

For each $J$ in (i), fix a vertex $a$ as in~\eqref{eq:W}.
Its member has no center, so it is not $C$. Also $a\notin T$,
since $x\notin\Np(a)$. After the switch~\eqref{eq:switch}, this
member survives without a center and $\Np_{\tau'}(a)=\Np_\tau(a)$.
If $P\subseteq W$, the vertex $a$ chosen for $P$ satisfies
$\partial P\subseteq\Np_{\tau'}(a)\cap A$. Since $|\partial P|=k\ge2$,
Lemma~\ref{lem:structure} implies that $a$ is a center, a contradiction.
Thus $P$ is disjoint from $W$. So are $C$ and $T$, since $C$ is
involved in a violation and $T$ has no center. Hence all components
in $W$ survive.

If $b\in C$, let $W'=W\cup R$. Then $b\in R$ since $x\ne b$.
Otherwise let $D$ be the triangle containing $b$ and put
$W'=W\cup R\cup D$. Let $su\in L$ join $D$ to $C$ before the switch,
with $s\in D$ and $u\in C$, and write $R=uu'$. By~\eqref{eq:path},
$d^-_\tau(z)=1$ for every $z\in\Np_\tau(s)\setminus\{u\}$.
Since $d^-_\tau(u')=2$, we have $u'\notin\Np_\tau(s)$. Thus
$\Np_{\tau'}(s)\cap R=\{u\}$.
The triangle $D$ retains its unique center $b$ and now satisfies (ii).

In both cases $W\cup\{b\}\subseteq W'$. Thus all the old
inclusions~\eqref{eq:W} hold with $W',y$ in place of $W,b$.
The old triangles still satisfy (ii), and $x\in B$ gives
\eqref{eq:W} for $R$. Since $y$ is a center in the new violation
and $|W'|>|W|$, this contradicts the maximality of $|W|$.
\end{proof}

\begin{proof}[Proof of Theorem~\ref{thm:main} for odd $d\ge5$]
The necessity follows from Section~\ref{sec:paley}. Conversely,
consider each connected component separately. Choose a signature
as in Lemma~\ref{lem:switch} and the two sets $C_0,C_{2k}$ by
Lemma~\ref{lem:hall}. Give them colors $0$ and $2k$, respectively,
and complete the coloring as described after Lemma~\ref{lem:components}.
Color the remaining components of $M$ with $1,3,\ldots,2k-1$.
Adding $d$ modulo $2d$ at each vertex switched an odd number of
times gives a circular $(2d,2)$-coloring of $(G,\sigma)$.
\end{proof}

\begin{corollary}\label{cor:algorithm}
For $d\ge4$ and $\Delta(G)\le d$, one can find a circular
$(2d,2)$-coloring of $(G,\sigma)$ or a forbidden subgraph in
polynomial time.
\end{corollary}
\begin{proof}
Work componentwise. Only copies of $K_{d+1}$ need be checked for the
exceptions. In each such clique, fix a vertex $v$ and switch $\Nm(v)$
to make all edges at $v$ positive. For a fixed $v$, all switching
equivalent signatures give the same result, since a switch preserving
these signs has empty cut.
For $\negcl{d+1}$ all remaining edges are negative. For $\SP$ try each
vertex as the one outside the negative pentagon.

For even $d$ use Section~\ref{sec:paley}. For odd $d$ repeatedly
switch a vertex or the ends of a positive edge to decrease the list
preceding Observation~\ref{obs:switch} until the signature is stable.
If there is no violation, apply Lemma~\ref{lem:hall}.

Otherwise let $W=\varnothing$ and take a center $b$ in a member involved in a violation.
Make the switch~\eqref{eq:switch} prescribed by $b$. As in the proof of
Lemma~\ref{lem:switch}, this preserves the list whether or not the new
signature is stable. Retest stability. If it fails, make a decreasing
switch and restart.
If stability holds, the number of violations cannot increase.
If it drops, restart. In case of equality the proof of
Lemma~\ref{lem:switch} gives $W',y$ in place of $W,b$, using only
stability of both signatures. Continue with these choices.
Each extension adds at least $k$ vertices to $W$ and produces a new
$(k+1)$-clique $B$ containing a vertex $x$ as in~\eqref{eq:W}.
All these cliques survive subsequent extensions as distinct members
without centers, disjoint from the growing set $W$. Thus there are
at most $\lfloor |V(G)|/(2k+1)\rfloor$ consecutive extensions.

The counts have polynomially bounded ranges, as the odd cycles
in~\ref{cond:cycle} are vertex-disjoint. To test stability one need only
consider $|V(G)|+|E(G)|$ possible switches. The remaining steps use connectivity tests,
distance orderings and augmenting paths. For $d\ge2|V(G)|$ simply use
distinct colors $0,2,\ldots,2|V(G)|-2$ in $\Z_{2d}$. Hence the algorithm is polynomial even for variable $d$.
\end{proof}

\section*{Declaration on the use of generative AI}
The author developed most of the ideas behind the proofs.
ChatGPT 6.3 (OpenAI) assisted in working out and checking the details,
particularly those of the switching arguments, and in drafting
and revising the manuscript. The author takes full responsibility
for the contents of this paper.


\begingroup\small
\begin{thebibliography}{99}
\setlength{\itemsep}{2pt}
\setlength{\parskip}{0pt}

\bibitem{Paley}
J. Bensmail, S. Das, S. Nandi, T. Pierron, S. Sen and \'E. Sopena,
\href{https://doi.org/10.1016/j.disc.2021.112664}{On the signed chromatic number of some classes of graphs},
\emph{Discrete Math.} \textbf{345} (2022), Article 112664.

\bibitem{Brooks}
R.~L. Brooks,
\href{https://doi.org/10.1017/S030500410002168X}{On colouring the nodes of a network},
\emph{Proc. Cambridge Philos. Soc.} \textbf{37} (1941), 194--197.

\bibitem{LW}
C. Li and Z. Wang,
Brooks' theorem for signed subcubic graphs,
\arxivref{2612.39530} (2026).

\bibitem{Lovasz}
L. Lov\'asz,
Three short proofs in graph theory,
\emph{J. Combin. Theory Ser. B} \textbf{19} (1975), 269--271.

\bibitem{MRS}
E. M\'a\v{c}ajov\'a, A. Raspaud and M. \v{S}koviera,
\href{https://doi.org/10.37236/4938}{The chromatic number of a signed graph},
\emph{Electron. J. Combin.} \textbf{23} (2016), Paper P1.14.

\bibitem{NWZ}
R. Naserasr, Z. Wang and X. Zhu,
\href{https://doi.org/10.37236/9938}{Circular chromatic number of signed graphs},
\emph{Electron. J. Combin.} \textbf{28} (2021), Paper P2.44.

\bibitem{NZ}
R. Naserasr and H. Zhou,
Brooks' theorem for signed graphs with $\Delta=3$,
unpublished revised manuscript. An earlier version is available as
\arxivref{2510.16490} (2025).

\bibitem{SS}
T. Schweser and M. Stiebitz,
\href{https://doi.org/10.1016/j.disc.2017.01.007}{Degree choosable signed graphs},
\emph{Discrete Math.} \textbf{340} (2017), 882--891.

\bibitem{SignedGraphs}
T. Zaslavsky,
\href{https://doi.org/10.1016/0166-218X(82)90033-6}{Signed graphs},
\emph{Discrete Appl. Math.} \textbf{4} (1982), 47--74.

\bibitem{Zaslavsky}
T. Zaslavsky,
\href{https://doi.org/10.1016/0012-365X(82)90144-3}{Signed graph coloring},
\emph{Discrete Math.} \textbf{39} (1982), 215--228.

\end{thebibliography}
\endgroup
\end{document}